\documentclass[runningheads]{llncs}
\usepackage[utf8]{inputenc}
\usepackage{amsfonts,amssymb,amsmath}
\usepackage{mathtools}
\usepackage{stmaryrd}
\usepackage{tabularx}
\usepackage{multicol}
\usepackage{booktabs}
\usepackage{graphicx}
\usepackage{subcaption}
\usepackage{float}

\usepackage[T1]{fontenc}
\usepackage{graphicx}
\newcommand{\ud}{\,\operatorname{d}}
\newcommand{\R}{\mathbb{R}}
\newcommand{\N}{\mathbb{N}}

\newcommand{\Hhnc}{\boldsymbol H_h}
\newcommand{\dggrd}{\operatorname{grad}_{\operatorname{dg}}}
\newcommand{\dgdiv}{\operatorname{div}_{\operatorname{dg}}}

\newcommand*{\ldblbrace}{\{\mskip-5mu\{}
\newcommand*{\rdblbrace}{\}\mskip-5mu\}}

\begin{document}
\title{Numerical study of discontinuous Galerkin approximations to the first-order evolutionary form of the wave equation}
\titlerunning{DG schemes for the first-order evolutionary wave system}
%
\author{
Pavel Shamko\inst{1}\orcidID{0009-0006-0293-1214}
\and
Mathias Anselmann\inst{1}\orcidID{0000-0001-5035-4235}
\and
Markus Bause\inst{1}\orcidID{0000-0003-1180-4250} 
}
\authorrunning{P.\ Shamko, M.\ Anselmann and M.\ Bause}
%
\institute{Helmut Schmidt University, Faculty of Mechanical and Civil Engineering, Holstenhofweg 85, 22043 Hamburg, Germany,\\
\email{\{bause,shamkop\}@hsu-hh.de}}
\maketitle              
\begin{abstract}
We propose and investigate space-time discontinuous Galer\-kin (DG) finite element approximations of the wave equation that is recast as an evolutionary first-order system. The DG gradient and DG divergence operator on broken polynomial spaces are defined carefully. The solution of the algebraic system by GMRES iterations with geometric multigrid (GMG) preconditioning is addressed. The performance properties of the DG approach are illustrated by numerical experiments.

\end{abstract}
\section{Introduction}

As a prototype hyperbolic equation for more sophisticated systems of physical interest, for instance, in poromechanics or electromagnetism, we study solving 
\begin{subequations}
	\label{Eq:WP}
	\begin{alignat}{3}
		\label{Eq:WP_1}
		\partial_t^2 u - \nabla \cdot (c \nabla u ) & = f\,, && \;\; \text{in } \;
		\Omega  \times (0,T]\,,\\[1ex]
	     \label{Eq:WP_2}
		u (0) = u_0\,, \; \partial_t u(0) = u_1 \,, \; \text{in } \, \Omega \,, \quad 
		 u & = 0\,,  && \;\; \text{on } \,\partial\Omega \times (0,T]\,, 
	\end{alignat}
\end{subequations}
in an open bounded domain $\Omega \subset \R^d$, with $d\in \{2,3\}$, and for the final time $T>0$. For simplicity, the coefficient function $c >0$ in \eqref{Eq:WP_1} is assumed to be constant. Homogeneous Dirichlet conditions are prescribed in \eqref{Eq:WP_2} for simplicity. 

For numerical simulation, we rewrite \eqref{Eq:WP} as a first-order evolutionary problem. In the exponentially weighted-in-time  Bochner space
\begin{equation}
\label{Eq:BS}
H_\nu(\R; {\boldsymbol H}) \coloneqq \Big\{\boldsymbol w: \R \to \boldsymbol H :  \int_\R \| \boldsymbol w \|_{\boldsymbol H}^2 \operatorname{e}^{-2\nu t} \ud t < \infty \Big\}\,, \; 
 \boldsymbol  H \coloneqq (L^2(\Omega))^{d+1}\,,
 \end{equation}
for strictly positive weight parameter $\nu \in \R$ , we consider solving 
\begin{equation}
\label{Eq:EP}
(\partial_t  \boldsymbol M_0 + \boldsymbol A) \boldsymbol{U} = \boldsymbol F
\end{equation}
for the unknown function $\boldsymbol U \coloneqq (u^{(1)},\boldsymbol u^{(2)})^\top$, the right-hand side function $\boldsymbol{F}= (\partial_t^{-1}f,0)$, the skew selfadjoint operator
\begin{equation}
\label{Eq:DefOps}
\boldsymbol{A} = \begin{pmatrix}
0 & \operatorname{div}\\ \nabla_0 & \boldsymbol 0	
\end{pmatrix} :
\quad  	H^1_0(\Omega) \times \boldsymbol  H(\operatorname{div};\Omega) \to L^2(\Omega) \times  L^2(\Omega)^d\,, 
\end{equation}
with $\nabla_0$ being the gradient in $H^1_0(\Omega)$, and the bounded operator $\boldsymbol M_0 = \begin{pmatrix} 1 & 0\\ 0 & c^{-1} \end{pmatrix}$, where standard notation is used. Further, $\partial_t^{-\alpha}f$ is the (Riemann–Liou\-ville) fractional integral of order $\alpha>0$. Well-posedness of \eqref{Eq:EP} is ensured by the solution theory of R.\ Picard \cite[Thm.~6.2.6]{STW22}. Initial conditions can be implemented in \eqref{Eq:EP}  by a distributional right-hand side term; cf.~\cite[Sec.~6.2.5]{PMcG11} and \cite[Chap.~9]{STW22}.  

Evolutionary system formulations \eqref{Eq:EP} and related ones have recently been employed in wave propagation, poromechanics, electromagnetism or changing type phenomena, either for proving well-posedness of mathematical models or constructing structure preserving discretization schemes; cf., e.g., \cite{BFA25,F24,F21,FTW19,KLOP24,M24}. The latter is an important issue for the reliable and accurate approximation of solutions with complex structure. Further, an explicit approximation of physical quantities that are of higher interst in practice than the solution of the partial differential equation itself can be obtained; cf.~\cite{BFA25}. The theory of first-order symmetric Friedrichs systems (cf.~\cite[Chap.~7]{PE12}) is a related but different approach in that a second hyperbolic problem is also recovered as a first-order system. 

For the numerical approximation of solutions to \eqref{Eq:EP}, we propose discontinuous Galerkin finite element methods (DG-STFEMs) for both, the space variables and the time variable. STFEMs offer appreciable advantages like the natural construction of families of schemes including higher order members for improved accuracy on economical meshes, the natural approximation of coupled and nonlinear systems and the feasibility of a-posteriori goal-oriented error control and mesh adaptivity by duality techniques. Global (holistic) and local (time stepping) approaches were prosed and studied in the literature; cf., e.g., \cite{BFA25,ABMS24,CDW22,DFWZ19,ST22} and the references therein. We propose a local formulation, but use piecewise polynomials of higher order in space and time. DG techniques \cite{DF15,PE12,R08} for the approximation of the space variables offer high flexibilty in the approximation of solutions to partial differential equations. By employing the DG approach we bypass the $\boldsymbol H(\operatorname{div};\Omega)$ conforming approximation in \eqref{Eq:EP} and feature the natural implementation of DG-STFEM.

\section{Space-time discontinuous Galerkin approach}

For the time discretization, we decompose $I=(0,T]$ into $N$ subintervals $I_n=(t_{n-1},t_n]$, for $n=1,\ldots,N$, where $0=t_0<t_1< \cdots < t_{N-1} < t_N = T$ such that $I=\bigcup_{n=1}^N I_n$. We put $\tau := \max_{n=1,\ldots, N} \tau_n$ with $\tau_n = t_n-t_{n-1}$. For the space discretization, let the mesh $\mathcal{T}_h=\{K\}$ denote a decomposition of the polyhedron $\Omega$ into  quadrilateral or hexahedral elements $K$ with meshsize $h=\max\{h_K  :  K\in \mathcal T_h\}$ for  $h_K:=\operatorname{diam}(K)$. The mesh is assumed to be conforming and shape-regular; cf.~\cite{R08}. The assumptions about $\mathcal{T}_h$ are sufficient to derive inverse and trace inequalities; cf.~\cite[Chap.~1]{PE12}. Further, optimal polynomial approximation properties are satisfied; cf.~\cite[Thm.~2.6]{R08}. Simplicial triangulations can be considered similarly. For any $K\in \mathcal T_h$ we denote by $\boldsymbol n_K$ the outward unit normal to the faces (edges for $d=2$) of $K$. We let $\mathcal E_h$ be the union of the boundaries of all elements of $\mathcal T_h$. Let $\mathcal E_h^i = \mathcal E_h \backslash \partial \Omega$ be the set of interior faces (edges if $d=2$) and $\mathcal E_h^\partial =\mathcal E_h\backslash \mathcal E_h^i$ denote the union of all boundary faces.  

In the discrete scheme, we use a modification of the standard right-sided Gau{ss}--Radau quadrature formula for the evaluation of the integrals in time,
\begin{equation}
	\label{Eq:GRF}
	Q_{n}[w]_\nu \coloneqq \frac{\tau_n}{2}\sum_{\mu=0}^{k} \hat \omega_\mu w(t_{n,\mu}) \approx  \int_{I_n} \operatorname{e}^{-2\nu (t-t_{n-1})}  w(t) \ud t\,,  
\end{equation}
where $t_{n,\mu}=T_n(\hat t_{\mu})$, for $ \mu = 0,\ldots ,k$, are the quadrature points on $I_n$ and $\hat  \omega_\mu$ the corresponding weights. Here, $T_n(\hat t\,):=(t_{n-1}+t_n)/2 + (\tau_n/2)\hat t$ is the affine transformation from the reference interval $\hat I = (-1,1]$ to $I_n$ and $\hat t_{\mu}$, for $\mu = 0,\ldots,k$, are the quadrature points of the weighted Gau{ss}--Radau formula on $\hat I$, such that for all polynomials $p\in \mathbb P_{2k}(\hat I;\R)$ are integrated exactly. We put
\begin{equation*}
	Q_n[\vec v,\vec w]_\nu  \coloneqq  Q_{n}[\langle \boldsymbol{v},\boldsymbol{w}\rangle_{\boldsymbol H}]_\nu \,.
\end{equation*}

For $r\in \N_0$, let $W_r(K)$ be given by the mapped version of the $\mathbb Q_{r}$ element. For any $r\in \N_0$, the discrete space $\boldsymbol H_h$ of broken polynomials is given by 
\begin{equation*}
\label{Eq:DefYhr}
\boldsymbol H_h \coloneqq   Y_h^r \times (Y_h^r)^d\,, \;\; Y_h^r :=  \{ w_h \in L^2(\Omega) \; : \;  w_h{}_{|K} \in W_r(K)\; \; \forall K\in \mathcal T_h \}\,.
\end{equation*}
For $k\in \N_0$, the fully discrete solution and test space is now defined by
\begin{equation*}
	\label{Eq:DefYk} 
	\vec Y_{\tau,\nu}^k (\boldsymbol H_h) := \left\{\vec  w_\tau \in H_\nu (0,T;\boldsymbol H_h) :  \vec w_\tau{}_{|I_n} \in \mathbb P_k(I_n;\boldsymbol H_h)\; \forall I_n\,, \; \vec w_\tau(0) \in \boldsymbol H_h \right\}\,,
\end{equation*}
where $\mathbb P_k(I_n;\boldsymbol H_h)$ is the space of $\boldsymbol H_h$-valued polynomials of degree at most $k$ defined on $I_n$. Finally, we need to define DG counterparts of the gradient and divergence operator on broken polynomial spaces.  
\begin{definition}[DG derivatives]
\label{Def:divgrdDG}
The DG gradient operator $\dggrd: Y_h^r \to {((Y_h^r)^{d})}^\ast$ and the DG divergence operator $\dgdiv: (Y_h^r)^{d}\to ({Y_h^r})^\ast$ are defined by 
\begin{align*}
			\langle  \dggrd y_h , \vec{z}_h\rangle & := \langle \operatorname{grad}_h y_h, \vec{z}_h \rangle - \sum_{e\in \mathcal E_h^i} \langle \llbracket y_h \rrbracket, \ldblbrace \vec{z}_h\rdblbrace  \cdot \vec{n}_e \rangle_{e} - \sum_{e\in \mathcal E_h^\partial} \langle y_h ,  \vec{z}_h   \cdot \vec{n}_e \rangle_{e} \,, \\[1ex]
			\langle  \dgdiv \vec{z}_h , y_h\rangle & := \langle \operatorname{div}_h \vec{z}_h, y_h \rangle - \sum_{e\in \mathcal E_h^i} \langle \llbracket \vec{z}_h \rrbracket \cdot \vec{n}_e , \ldblbrace y_h \rdblbrace \rangle_{e}  - \sum_{e\in \mathcal E_h^\partial} \langle \vec{z}_h  \cdot \vec{n}_e , y_h \rangle_{e} 
\end{align*}
for all $y_h \in Y_h^{r}$ and $\vec{z}_h \in (Y_h^r)^d$,  where standard notation (cf.~\cite{PE12}) is used for the averages and jumps, $\ldblbrace w \rdblbrace_e \coloneqq  (w^{+}+ w^{-})/2$ and $\llbracket w \rrbracket_e \coloneqq  w^{+} -  w^{-} $.
\end{definition}

The operators $\dggrd$ and $\dgdiv$ satisfy a DG counterpart of skew-selfadjoint\-ness; cf.\ \cite[Lem.~3.4]{BFA25}.  Following the construction principle in \cite{BFA25}, the fully discrete problem now reads as follows. 

\begin{problem}[Fully discrete problem]
	\label{Prob:FdPnc}
	Let $\boldsymbol U_{0,h} \in \Hhnc$ approximate $\boldsymbol U(t_0)\in\boldsymbol H$ in \eqref{Eq:EP} and $\boldsymbol{A}_h \coloneqq \begin{pmatrix}
		0 &  \dgdiv  \\  \dggrd  & \boldsymbol 0 \end{pmatrix}$. Find $\boldsymbol U_{\tau,h} = (u^{(1)}_{\tau,h},\boldsymbol u^{(2)}_{\tau,h})^\top\in Y_{\tau,\nu}^k(\Hhnc)$ such that 
	\begin{equation}
		\label{Eq:FdPnc1}
		\begin{aligned}
			Q_n[(\partial_t \boldsymbol M_0 &  + \boldsymbol A_h)\boldsymbol U_{\tau,h},\boldsymbol V_{\tau,h}]_\nu
			+ Q_{n}[J_\partial(\boldsymbol U_{\tau,h},\boldsymbol V_{\tau,h})+J_\gamma(\boldsymbol U_{\tau,h},\boldsymbol V_{\tau,h})]_\nu \\[1ex]
			& + \langle \boldsymbol M_0 \llbracket\boldsymbol U_{\tau,h} \rrbracket_{n-1}, \boldsymbol V_{\tau,h}^{+,n-1}\rangle_{\boldsymbol H} = Q_n[\boldsymbol F,\boldsymbol V_{\tau,h}]_\nu 
		\end{aligned}
	\end{equation}
	for all $\boldsymbol V_{\tau,h} = (v^{(1)}_{\tau,h},\boldsymbol v^{(2)}_{\tau,h})^\top \in Y_{\tau,\nu}^k(\Hhnc)$ and $n\in \{1,2,\ldots,N\}$, where 
	\begin{align*}
		J_\partial(\boldsymbol U_{\tau,h},\boldsymbol V_{\tau,h}) & := - \sum_{e\in \mathcal E_h^\partial} \langle  \boldsymbol u_{\tau,h}^{(2)} \cdot \boldsymbol n_e,  v_{\tau,h}^{(1)} \rangle_e 	\,, \\[1ex]
		J_\gamma(\boldsymbol U_{\tau,h},\boldsymbol V_{\tau,h}) & := \sum_{e\in \mathcal E_h}  \dfrac{\gamma_1}{h} \langle \llbracket u_{\tau,h}^{(1)}\rrbracket, \llbracket v_{\tau,h}^{(1)}\rrbracket\rangle_e + \sum_{e\in \mathcal E_h^i}  \dfrac{\gamma_2}{h} \langle \boldsymbol \llbracket \boldsymbol u_{\tau,h}^{(2)} \cdot \boldsymbol n_e \rrbracket, \llbracket \boldsymbol v_{\tau,h}^{(2)}\cdot \boldsymbol n_e \rrbracket \rangle_e  
	\end{align*}
	with parameters $\gamma_i>0$, for $i\in \{1,2\}$, and 
	\begin{equation}
		\label{Eq:FdPnc2}
		\llbracket\boldsymbol U_{\tau,h} \rrbracket_{n-1} : = \left\{ \begin{array}{@{}ll} \boldsymbol U_{\tau,h}^+(t_{n-1}) - \boldsymbol U_{\tau,h}^-(t_{n-1})\,, & \text{for} \;\; n\in \{2,\ldots,N\}\,, \\[1ex]
			\boldsymbol U_{\tau,h}^+(t_{n-1}) - \boldsymbol U_{0,h}\,, & \text{for} \;\; n = 1\,,
		\end{array}\right.
	\end{equation}
	for $\boldsymbol U_{\tau,h},\boldsymbol V_{\tau,h}\in Y_{\tau,\nu}^k(\Hhnc)$, with $\boldsymbol V_{\tau,h}^{+,n-1}= \boldsymbol V_{\tau,h}^+(t_{n-1}) \coloneqq \lim_{t \rightarrow t_{n-1}} \boldsymbol V_{\tau,h}{}_{| I_n} (t)$.
\end{problem}

For an interpretation of $J_\partial(\cdot)$ and $J_\gamma(\cdot)$ in \eqref{Eq:FdPnc1} we refer to \cite{BFA25}. For the scheme of Problem~\ref{Prob:FdPnc} there holds the following error estimate (cf.~\cite{BFA25,FTW19}). 
\begin{theorem}
Let $\boldsymbol U$ with $\boldsymbol U(t_0)=\boldsymbol U_0$ be a sufficiently regular solution of \eqref{Eq:EP}. For the DG solution $\boldsymbol  U_{\tau,h}$ of Problem~\ref{Prob:FdPnc} there holds that
\begin{equation}
\label{Eq:ErrEst}
\sup_{t\in [0,T]} \|  \vec U(t)-  \vec U_{\tau,h}(t) \| + \|  \vec U-  \vec U_{\tau,h}\|_{\nu} \lesssim \tau^{k+1} + h^{r}\,,
\end{equation}
where $\| \cdot \|_\nu$ is the norm that is induced by the definition of $H_\nu(\R;\boldsymbol H)$ in \eqref{Eq:BS}.
\end{theorem}

\section{Algebraic solver}
\label{Sec:AlgSol}

To solve the algebraic counterpart of Problem \ref{Prob:FdPnc}, we use flexible GMRES iterations that are preconditioned by a single  step of a $V$-cycle geometric multigrid (GMG) algorithm. By the authors of this work,  this technique has been proposed and investigated before in \cite{AB23,ABMS24} for space-time finite element discretizations of the Navier--Stokes equations and the hyperbolic-parabolic poroelasticity system in second-order in space formulation. For the smoothing operation of GMG, a local Vanka-type operator is used. The Vanka smoother is applied on patches of elements and not elementwise. This concept follows \cite{ABMS24} where all the details of the smoother are presented. The necessity for its patchwise instead of elementwise application comes through the interelement coupling of unknowns by the occurence of the average and jump terms in \eqref{Eq:FdPnc1}. We note that the algebraic solver technology is used here for the discretization of a system involving first-order differential operators in time and space only, which is in contrast to \cite{AB23,ABMS24}. The robustness of the GMG preconditioning is preserved; cf.~Sec.~\ref{Sec:NumExp}.

\section{Numerical investigations}
\label{Sec:NumExp}

We study the numerical performance properties of our DG scheme proposed in Problem~\ref{Prob:FdPnc} and the GMG preconditioned  solver described in Sec.~\ref{Sec:AlgSol}. The implementation was done in an inhouse frontend solver for the deal.II library \cite{Africa24}. Even though the error analysis of DG scheme proposed in Problem~\ref{Prob:FdPnc} relies on the application of the exponentially weighted Gauss--Radau quadrature formula \eqref{Eq:GRF}, our performed numerical computations indicate that the non-weighted Gauss--Radau  formula is sufficient to preserve the convergence rates of \eqref{Eq:ErrEst}. For convenience, this is done here by using the standard Gauss--Radau  formula.

\paragraph{1.\ Experiment: Convergence study. }

To illustrate the error estimate \eqref{Eq:ErrEst}, a numerical convergence study was performed. For this, we let $\Omega=(0,1)^2$, $I=(0,1]$ and, for simplicity, $c=1$. We prescribe the solution $\boldsymbol U=(u^{(1)}, \boldsymbol u^{(2)})^\top$ to \eqref{Eq:EP} by
\begin{subequations}
\label{Eq:AnaSol}
\begin{alignat}{2}
&u^{(1)}(\boldsymbol x,t)= \frac{1}{4} \sin(2\pi t) \bigl[1+\sin{(2\pi (x_1-0.25))}\bigr] \bigl[1+\sin{(2\pi (x_2-0.25))}\bigr]\,,\\
&\boldsymbol u^{(2)}(\boldsymbol x, t) = \frac{1}{4}\cos(2\pi t) \begin{pmatrix} 
\cos(2\pi(x_1-0.25)) \bigl[1+\sin(2\pi (x_2 - 0.25))\bigr] \\
\cos(2\pi(x_2-0.25)) \bigl[1+\sin(2\pi (x_1 - 0.25))\bigr]
\end{pmatrix}.
\end{alignat}
\end{subequations}
The right-hand side function $\boldsymbol{F}$, or $f$ respectively, is computed from \eqref{Eq:EP}. 

We measure the approximation error $\boldsymbol E \coloneqq  \boldsymbol U - \boldsymbol U_{\tau, h}$ by means of the $L^2(\boldsymbol L^2)$ norm and an approximation to the $L^{\infty}(\boldsymbol L^2)$ norm, given by
\begin{equation}
\label{Eq:ErrNrm}
    ||\boldsymbol e||_{L^\infty(\boldsymbol L^2)}\approx \max\{ \| \boldsymbol e_{|I_n}(t_{n,m})\|_{\boldsymbol L^2} : m=1,\ldots , M, \;\; n=1,\ldots ,N\}
\end{equation}
with $M=100$, where $t_{n,m}$, for $m=1,\ldots , M$, denotes the set of Gauss quadrature nodes on $I_n$. To illustrate the error estimate \eqref{Eq:ErrEst}, we investigate the space-time convergence of the solution to Problem~\ref{Prob:FdPnc} for different polynomial degrees in space $r$ and time $k$ by successively refining the spatial mesh of quadrilateral elements and halving the time step size. The coarsest spatial mesh is of width $h_0=0.25$, and the largest time step size is chosen as $\tau_0=0.2$. The widths of the refined meshes are $h_i=2^{-ref}\cdot h_0$ and $\tau_i=2^{-ref}\cdot \tau_0$, for $ref=1,\ldots,4$.

For the convergence study, we used the direct \textit{SuperLU\_DIST} solver from the Amesos library. This was done only in order to avoid additional errors from the iterative solution of the algebraic systems. The computed errors and resulting experimental orders of convergence are summarized in Table~\ref{Tab:Conv1}. The expected convergence rates of the error estimate \eqref{Eq:ErrEst} are nicely confirmed. 

\begin{table}[t]
	\centering
	    \begin{tabular}{l}
            \begin{tabular}{ccccccccc}
            \multicolumn{9}{c}{$r=2$, $k=1$} \\
            \toprule
			  $ref$ &
			{ $\|  e^{(1)}  \|_{L^2(\boldsymbol  L^2)} $ } & {EOC} &
			{ $\| \boldsymbol e^{(2)}  \|_{L^2(\boldsymbol L^2)} $ } & {EOC} &
            { $\|  e^{(1)}  \|_{L^{\infty}(\boldsymbol L_2)} $ } & {EOC} &
            { $\|  \boldsymbol e^{(2)}  \|_{L^{\infty}(\boldsymbol L_2)} $ } & {EOC}\\
                %
			\cmidrule(lr){2-3}
            \cmidrule(lr){4-5}
            \cmidrule(lr){6-7}
            \cmidrule(lr){8-9}
            0 & 3.2226e-02 & {--} & 2.7240e-02 & {--} & 6.3751e-02 & {--} & 8.2036e-02 & {--} \\
			  1 & 6.8639e-03 & 2.23 & 5.7239e-03 & 2.25 & 1.8271e-02 & 1.80 & 2.3164e-02 & 1.82 \\
			  2 & 1.6252e-03 & 2.08 & 1.3408e-03 & 2.09 & 4.8955e-03 & 1.90 & 5.9897e-03 & 1.95 \\
            3 & 4.0021e-04 & 2.02 & 3.2749e-04 & 2.03 & 1.2498e-03 & 1.97 & 1.5211e-03 & 1.98 \\
            4 & 9.9672e-05 & 2.01 & 8.1457e-04 & 2.01 & 3.1407e-04 & 1.99 & 3.8291e-04 & 1.99 \\
                \bottomrule
            \end{tabular}\\
            \mbox{}\\
            \begin{tabular}{ccccccccc}
            \multicolumn{9}{c}{$r=3$, $k=2$} \\
            \toprule
			  $ref$ &
			{ $\|  e^{(1)}  \|_{L^2(\boldsymbol  L^2)} $ } & {EOC} &
			{ $\| \boldsymbol e^{(2)}  \|_{L^2(\boldsymbol L^2)} $ } & {EOC} &
            { $\|  e^{(1)}  \|_{L^{\infty}(\boldsymbol L_2)} $ } & {EOC} &
            { $\|  \boldsymbol e^{(2)}  \|_{L^{\infty}(\boldsymbol L_2)} $ } & {EOC}\\
                %
			\cmidrule(lr){2-3}
            \cmidrule(lr){4-5}
            \cmidrule(lr){6-7}
            \cmidrule(lr){8-9}
            0 & 2.6540e-03 & {--} & 2.3441e-03 & {--} & 9.4617e-03 & {--} & 1.1740e-02 & {--} \\
			1 & 3.2581e-04 & 3.03 & 2.8503e-04 & 3.04 & 1.2546e-03 & 2.92 & 1.4834e-03 & 2.98 \\
			2 & 4.0234e-05 & 3.02 & 3.4010e-05 & 3.07 & 1.5685e-04 & 3.00 & 1.9156e-04 & 2.95 \\
            3 & 5.0156e-06 & 3.00 & 4.1252e-06 & 3.04 & 1.9714e-05 & 2.99 & 2.4130e-05 & 2.99 \\
            4 & 6.2685e-07 & 3.00 & 5.1341e-07 & 3.00 & 2.4684e-06 & 3.00 & 3.0241e-06 & 3.00 \\
                \bottomrule
            \end{tabular}\\
            \mbox{}
	\end{tabular}%
	\caption{%
	 Computed errors $\boldsymbol E = (e^{(1)},\boldsymbol e^{(2)})^\top \coloneqq  \boldsymbol U - \boldsymbol U_{\tau, h}$  and experimental orders of convergence (EOC) on space-time refinement levels ($ref$) for different polynomial degrees in space $r$ and time $k$ and the solution \eqref{Eq:AnaSol} with norm \eqref{Eq:ErrNrm}. 
	}
	\label{Tab:Conv1}
	\end{table}

\paragraph{2.\ Experiment: Huygens’ wave.}

\begin{figure}[H]
    \centering
    \begin{subfigure}{0.49\textwidth}
        \centering
        \includegraphics[width=\textwidth]{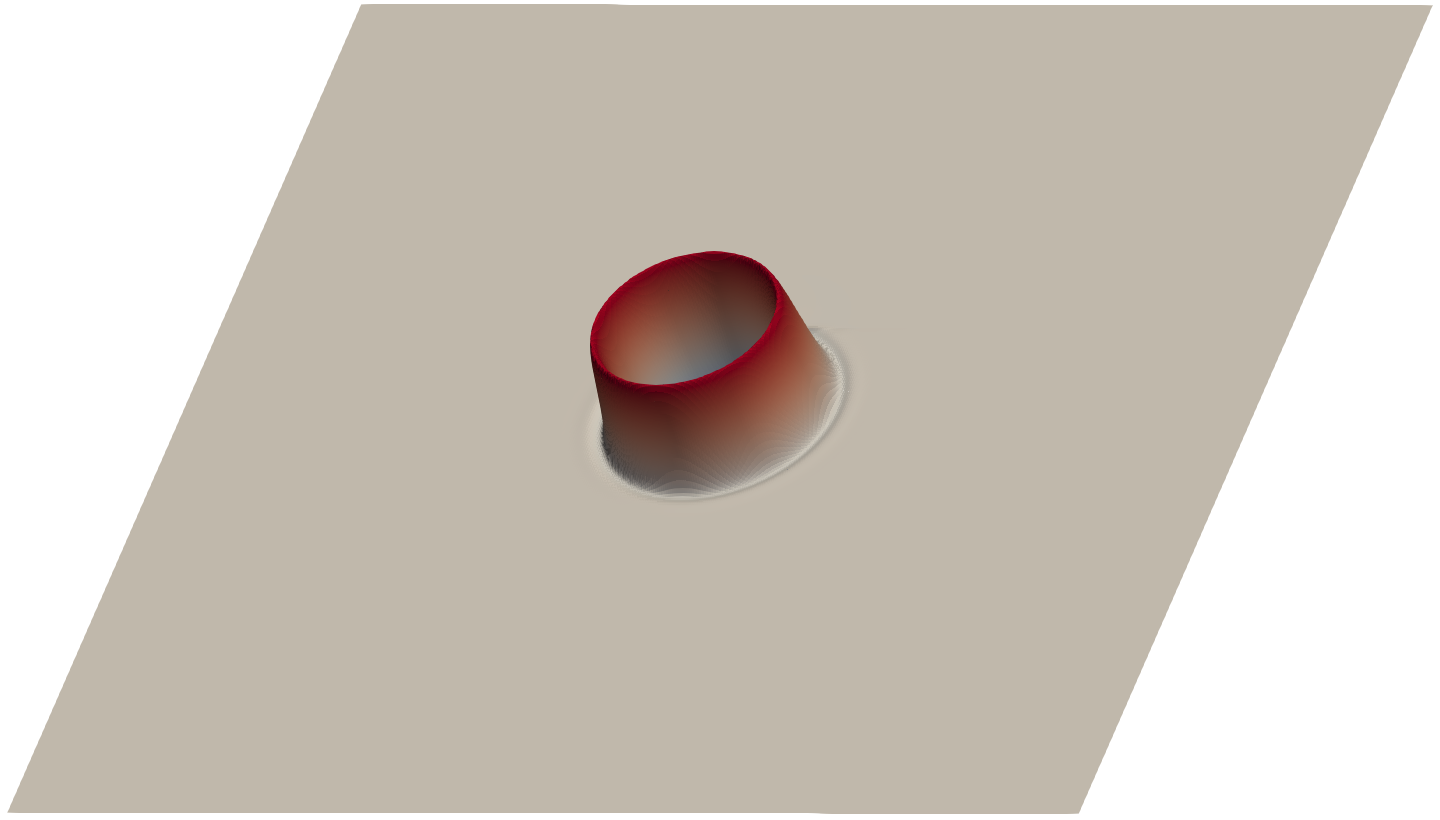}
        \caption{$t=0.17$}
    \end{subfigure}
    \begin{subfigure}{0.49\textwidth}
        \centering
        \includegraphics[width=\textwidth]{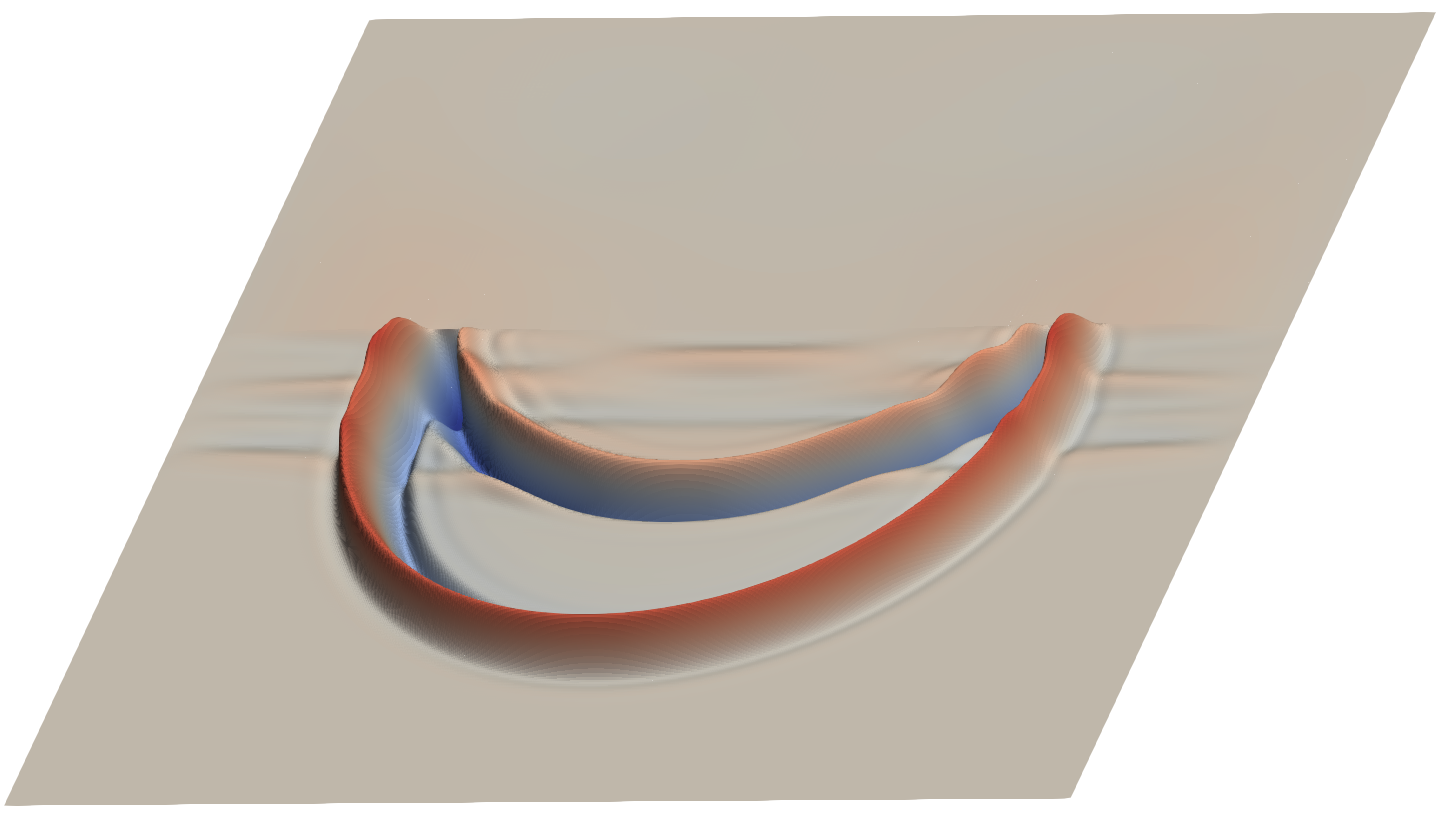}
        \caption{$t=0.62$}
    \end{subfigure}

    \caption{Computed wave pattern at different time points.}
    \label{fig:Huygens}
\end{figure}

Now we demonstrate the application of the DG scheme proposed in Problem~\ref{Prob:FdPnc} along with the tailored GMRES/GMG solver of Sec.~\ref{Sec:AlgSol} to a more sophisticated problem that is of interst in practice, for instance, in seismicity or structural health monitoring by ultrasonic waves. We consider wave propagation in a layered medium. We let $\Omega = (-1,1)^2$,  $I=(0,1]$ and the heterogeneous coefficient $c$ be defined by $c(\boldsymbol x) =1$ for $x_2<0.2$ and $c(\boldsymbol x) =49$ for $x_2 \geq 0.2$, following a benchmark configuration proposed in \cite{BGR10}. We also refer to \cite{ABBM20}. Homogeneous Dirichlet boundary conditions are prescribed on $\partial \Omega$. Wave propagation is stimulated by the initial condition for $\boldsymbol U=(u^{(1)},\boldsymbol u^{(2)})^\top$, given by 
\begin{equation}
\label{Eq:RegDrc}
		u^{(1)}(\boldsymbol x,0) = e^{-|20\boldsymbol x|^2}(1-|20\boldsymbol x|^2)\Theta(1-|20 \boldsymbol x|)\,, \quad 
		\boldsymbol u^{(2)}(\boldsymbol x,0) = \boldsymbol{0}\,,
\end{equation}
where $\Theta(x)$ is the Heaviside function. At the interface of discontinuity of the coefficient $c$, the regularized Dirac impulse in \eqref{Eq:RegDrc}, with its center in the origin and radius $r=0.05$, propagates backwards and is transmitted into the medium of higher wave velocity. By Huygens' principle, an additional wave (Huygens' wave) travels some distance parallel to the discontinuity and then backwards. The evolution in time of the wave pattern for polynomial degrees $r=3$ and $k=2$ and step sizes $h=0.00625$ and $\tau=0.025$ is illustrated in Fig.~\ref{fig:Huygens}.

Finally, we investigate the performance properties of the GMG-preconditioner with patchwise local Vanka smoother for GMRES iterations; cf.\ Sec.~\ref{Sec:AlgSol}.  Challenges for the GMG preconditioner come through the resolution in space and the higher order (piecewise) polynomial approximation in space and time. The discontinuity of the coefficient puts a facet of further complexity on the algebraic system and the smoother of high frequency error components on the levels of the multigrid hierarchy. The convergence history of our performed computations is summarized in Table~\ref{Tab:GMRES}. We observe that the number of iterations remains robust, or even decreases, for mesh refinement in space. This efficiency is usually expected from geometric multigrid preconditioner. Moreover, we observe robustness of the solver with respect to the polynomial degrees of the discretization and its almost independency from the magnitude of the time step size. 

\begin{table}
	\centering
	\begin{tabular}{l}
		\begin{tabular}{cc|cc|cc|cc@{\;\;}}
        \multicolumn{8}{c}{$r=3$, $k=2$} \\
			\toprule
			   & & \multicolumn{2}{c|}{$\tau=0.1$} & \multicolumn{2}{c|}{$\tau=0.05$} & \multicolumn{2}{c}{$\tau=0.025$} \\
            \cmidrule(lr){3-8}
	       $ref$ & DOF & $\eta_{\text{GMRES}}$ & $t_{\text{wall}}$ [s] & $\eta_\text{GMRES}$ & $t_{\text{wall}}$ [s] & $\eta_\text{GMRES}$ & $t_{\text{wall}}$ [s]\\
			\cmidrule(r){1-8}
			0 & 54756 & 5.8 & 45 & 3.6 & 57 & 2.0 & 75 \\
			1 & 224676 & 3.6 & 107 & 2.8 & 166 & 1.9 & 225 \\
			2 & 910116 & 2.6 & 317 & 2.0 & 463 & 1.8 & 804 \\
                3 & 3663396 & 2.2 & 1060 & 2.0 & 1828 & 2.0 & 3118 \\
			\bottomrule
		\end{tabular}\\
            \mbox{}\\
		\begin{tabular}{cc|cc|cc|cc@{\;\;}}
        \multicolumn{8}{c}{$r=4$, $k=3$} \\
			\toprule
			   & & \multicolumn{2}{c|}{$\tau=0.1$} & \multicolumn{2}{c|}{$\tau=0.05$} & \multicolumn{2}{c}{$\tau=0.025$} \\
            \cmidrule(lr){3-8}
	       $ref$ & DOF & $\eta_{\text{GMRES}}$ & $t_{\text{wall}}$ [s]& $\eta_{\text{GMRES}}$ & $t_{\text{wall}}$ [s]& $\eta_{\text{GMRES}}$ & $t_{\text{wall}}$ [s]\\
			\cmidrule(r){1-8}
			0 & 115248 & 4.9 & 184 & 3.8 & 252 & 2.0 & 304 \\
			1 & 470448 & 3.3 & 562 & 2.8 & 710 & 1.8 & 1039 \\
			2 & 1900848 & 2.1 & 1432 & 1.9 & 1841 & 1.6 & 3053 \\
            3 & 7660848 & 2.0 & 4921 & 1.8 & 7301 & 1.7 & 12987 \\
			\bottomrule
		\end{tabular}\\
        \mbox{}
	\end{tabular}%
	\caption{%
	 Average number of iterations per time step $\eta_{\text{GMRES}}$ and wallclock time $t_{\text{wall}}$ in seconds of GMG-preconditioned GMRES solver for different number of spatial refinement levels ($ref$), time step sizes $\tau$ and polynomial degrees in space $r$ and time $k$, conducted on Intel Xeon 8360Y CPU with 18 MPI processes. 
	}
	\label{Tab:GMRES}
	\end{table}

\vspace{-1cm}
\begin{credits}
\subsubsection{\ackname} 
Computational resources (HPC system HSUper) have been provided by the project
hpc.bw, funded by dtec.bw - Digitalization and Technology Research Center of the
Bundeswehr. dtec.bw is funded by the European Union - NextGenerationEU.
\end{credits}
%
%
%
%

\end{document}